\documentclass[12pt,reqno]{amsart}
\usepackage{amsfonts,amssymb,latexsym,amsmath,amsthm,color,dsfont}
\usepackage{listings}
\usepackage{textcomp}
\usepackage{bm}
\usepackage{diagbox} 
\usepackage{enumerate,enumitem,cite}
\usepackage{stmaryrd}
\usepackage{fullpage}
\usepackage{multirow}
\usepackage{makecell,array}
\usepackage{tablefootnote}

\usepackage{tabularx}
\usepackage{graphicx, amsmath, amssymb, amsthm,anysize,float,booktabs,geometry}
\usepackage{pdflscape}
\usepackage{caption} 

\usepackage{hyperref}

\hypersetup{citecolor=red, linkcolor=blue, colorlinks=true}

\marginsize{2.54cm}{2.54cm}{2.54cm}{2.54cm}
\allowdisplaybreaks

\newcommand\F{\mathbb{F}}

\newcommand{\mc}{\mathcal}

\newcommand{\rank}{\mathrm{rank}}
\newcommand{\Tr}{\mathrm{Tr}}

\newcommand{\wt}{\mathrm{wt}}

\newcommand{\PG}{\mathrm{PG}}

\newcommand{\supp}{\mathrm{supp}}

\newcommand\PGSp{\mathrm{PGSp}}
\newcommand\GSp{\mathrm{GSp}}
\newcommand\Sp{\mathrm{Sp}}
\newcommand\PGammaSp{\mathrm{P\text{$\Gamma$}Sp}}

\theoremstyle{plain}
\newtheorem{theorem}{Theorem}[section]
\newtheorem{problem}[theorem]{Problem}
\newtheorem{lemma}[theorem]{Lemma}
\newtheorem{corollary}[theorem]{Corollary}

\newtheorem{proposition}[theorem]{Proposition}

\theoremstyle{definition}
\newtheorem{remark}[theorem]{Remark}

\newtheorem{example}[theorem]{Example}

\numberwithin{equation}{section}

\def\<{\langle}
\def\>{\rangle}

\title{Parameters of $m$-ovoids of symplectic polar spaces}
\author{Hanlin Zou}
\address{Hanlin Zou, School of Mathematics and Statistics,
Yunnan University, Kunming 650091, China}
\email{zouhanlin@ynu.edu.cn}
\date{}


\begin{document}
\maketitle

\begin{abstract}\vspace{-2em} 
We determine the complete parameter spectrum of $m$-ovoids of $W(3,q)$ for $q\equiv3\pmod{4}$ and for $q=9$, answering a question of Bamberg,
Law and Penttila for these cases. 
A key ingredient is the divisibility condition
$4\mid m(q^{r-1}-1)$, which we establish for every $m$-ovoid
of $W(2r-1,q)$ with $q$ odd and $r\geq 2$.
 We also construct irreducible $\frac{q-3}{2}$-ovoids of $W(3,q)$ for $q=9,13,17$.
\end{abstract}

\section{Introduction}
Let $q$ be a prime power and $r\geq 2$. Let $V$ be a $2r$-dimensional vector space over $\F_q$ equipped with a nondegenerate alternating bilinear form. The points of the symplectic polar space $W(2r-1,q)$ are the points of $\PG(2r-1,q)$, and its generators are the maximal totally isotropic subspaces of $V$. Each generator has vector space dimension $r$, and we call this the {\it rank} of $W(2r-1,q)$. When $r=2$, the polar space $W(3,q)$ is a generalized quadrangle whose generators are called lines.

An {\it $m$-ovoid} of $W(2r-1,q)$ is a set of points meeting every generator in exactly $m$ points. In particular, $1$-ovoids are called {\it ovoids}. The empty set is obviously a $0$-ovoid. Since each generator contains $\frac{q^r-1}{q-1}$ points, the full point set is a $\frac{q^r-1}{q-1}$-ovoid. These two sets are called the {\it trivial} $m$-ovoids. The complement of an $m$-ovoid is a $\left(\frac{q^r-1}{q-1}-m\right)$-ovoid. 

Moreover, a nontrivial $m$-ovoid $\mc{M}$ has the property that for each point $P$ of the polar space, the size of $\mc{M}\cap P^\perp$ takes only two values, $h_1$ if $P\in\mc{M}$ and $h_2$ if $P\notin\mc{M}$. Here $P^\perp$ is the polar hyperplane of $P$. Point sets with this property are called {\it intriguing sets}. An intriguing set is either an $m$ ovoid (if $h_1<h_2$) or a tight set (if $h_1>h_2$); see \cite{BKLP2007,BLP2009}. Intriguing sets are closely related to projective two-intersection sets, strongly regular graphs and two-weight codes; see \cite{BKLP2007} for these connections.

A central problem concerning $m$-ovoids is to determine which values of $m$ occur in a given polar space. 
For $r>2$, Thas \cite{Thas1981} proved that $W(2r-1,q)$ has no ovoid. Lower bounds on $m$ for nontrivial $m$-ovoids of these spaces were obtained by Bamberg, Kelly, Law and Penttila \cite{BKLP2007},
and subsequently improved by De Beule, Mannaert and
Smaldore \cite{DMS2024}.
On the construction side, Kelly \cite{Kelly2007}
obtained an $m'(q^t-1)/(q-1)$-ovoid of $W(2st-1,q)$ from an
$m'$-ovoid of $W(2s-1,q^t)$ by field reduction. 
For even $q$, Cossidente and Pavese constructed families of $(q+1)$-ovoids of $W(5,q)$ \cite{CP2014} and partitions of $W(4n-1,q)$ into $m$-ovoids \cite{CP2018}.
For odd $q$, Feng, Wang and Xiang \cite{FWX2020} applied cyclotomic strongly regular Cayley graphs to construct families of $m$-ovoids, some of which do not arise by field reduction from a symplectic polar space of smaller rank.

For $W(3,q)$, Bamberg, Law and Penttila explicitly asked which values of $m$ occur \cite[Question 9.3(a)]{BLP2009}. For even $q$, Cossidente, Culbert, Ebert and Marino \cite{CCEM2008} constructed $m$-ovoids for every $1\leq m\leq q$, settling the question in this case. For odd $q$, it is known that $W(3,q)$ has no ovoid \cite[Table 7.3]{HT2016}. Bamberg, Law and Penttila \cite{BLP2009} constructed $m$-ovoids for every even $m$ with $2\leq m\leq q-1$, as well as {\it hemisystems}, that is, $\frac{q+1}{2}$-ovoids. Thus it remains to determine which odd parameter $m$ can occur. Note that when $q\equiv 1\pmod{4}$, the hemisystem parameter $m=\frac{q+1}{2}$ is odd, and this is the only odd parameter currently known to occur for odd $q$. Our main result determines the parameter spectrum for $q\equiv3\pmod{4}$ and for $q=9$.

\begin{theorem}\label{thm:main}
Let $q$ be an odd prime power, and let $m$ be an integer with $0\leq m\leq q+1$.
\begin{enumerate}[label=(\roman*)]
\item If $q\equiv3\pmod{4}$, then $W(3,q)$ admits an $m$-ovoid if and only if $m$ is even.
\item If $q=9$, then $W(3,q)$ admits an $m$-ovoid if and only if
\[
m\in\{0,2,3,4,5,6,7,8,10\}.
\]
\end{enumerate}
\end{theorem}

The nonexistence part in Theorem \ref{thm:main}(i)
follows from a more general result that we prove in
Section \ref{sec:parity}. Let $S$ be a point set of $W(2r-1,q)$, where $q$ is odd and $r\geq 2$. We prove that if the intersection sizes of a point set $S$ with the generators of $W(2r-1,q)$ all have the same parity, then this parity determines $|S|$
modulo $4$ (Theorem \ref{thm:parity}). We then apply it to $m$-ovoids and deduce that $4\mid m(q^{r-1}-1)$ (Corollary \ref{cor:divisibility}). In rank two, this forces $m$ to be even when $q\equiv3\pmod{4}$. Together with examples of $m$-ovoids with $m$ even constructed by Bamberg, Law and Penttila
\cite{BLP2009}, this proves Theorem \ref{thm:main}(i).

For $q\equiv1\pmod{4}$, odd parameters other than the hemisystem
parameter can occur. In Section \ref{sec:examples}, we construct
an irreducible $\frac{q-3}{2}$-ovoid of $W(3,q)$ for $q=9,13,17$.
For $q=9$, this is a $3$-ovoid, whose complement is a
$7$-ovoid. These two parameters complete the spectrum in Theorem \ref{thm:main}(ii). The $3$-ovoid of $W(3,9)$ also answers Question 9.1 of
\cite{BLP2009}, which asks whether $W(3,q)$ admits a $3$-ovoid
for some odd prime power $q>5$. We also show in Section \ref{sec:final} that the linear stabilizer of any $m$-ovoid of $W(3,q)$ with odd parameter $m\neq\frac{q+1}{2}$ must have odd order.

\section{Restrictions on the parameters of $m$-ovoids}
\label{sec:parity}

For the rest of this paper, we assume that $q$ is odd and $r\geq 2$. Our aim is to derive a necessary condition on the parameter $m$ of an $m$-ovoid of $W(2r-1,q)$.
We study the wider class of point sets $S$ for which the intersection sizes of $S$ and the generators have the same parity. The size $|S|$ is the Hamming weight of the binary characteristic vector $\chi_S$, and the parity condition becomes a linear system over $\F_2$, with one equation for each generator. We analyze this system using a binary code introduced in Subsection \ref{subsec:code}. This allows us to show that the common parity determines $|S|$ modulo $4$, from which we deduce the desired condition on $m$.

\subsection{The binary code}\label{subsec:code}

Let $\mc{P}$ and $\mc{G}$ denote the sets of points and generators
of $W(2r-1,q)$, respectively, and set $\theta_j=1+q+\cdots+q^j$ for $j\geq 0$. There are $\theta_{2r-1}$ points, and each generator contains $\theta_{r-1}$ points. Let $N$ be the generator-point incidence matrix of $W(2r-1,q)$ over $\F_2$. For $S\subseteq\mc{P}$, write $\chi_S$ for its characteristic vector. Then the rows of $N$ are exactly the characteristic vectors $\chi_L$ of the generators $L\in\mc{G}$. For an extension field $K$ of $\F_2$, define
\[
\mc{C}_K=\langle\chi_L:L\in\mc{G}\rangle_{K}.
\]
We denote by $\mc{C}:=\mc{C}_{\F_2}$ the binary code, the row space of $N$ over $\F_2$. 
With respect to the usual dot product on $\F_2^{\mc{P}}$, we have
\[
\mc{C}^{\perp}=\ker(N).
\]
We next describe a generating set for this dual code.

For $P\in\mc{P}$, let $P^\perp$ denote its polar hyperplane which contains all points collinear with $P$, including $P$ itself.
The collinearity graph $\Gamma$ has vertex set $\mc{P}$, with
distinct points $P$ and $Q$ adjacent if $Q\in P^\perp$. The open neighborhood of $P$ is $N_\Gamma(P)=P^\perp\setminus\{P\}$, and the set of non-neighbors of $P$ is 
\[
T_P:=\mc{P}\setminus N_\Gamma(P)=\{P\}\cup(\mc{P}\setminus P^\perp).
\]
For brevity, we set $g_P=\chi_{T_P}$. For an extension field $K$ of $\F_2$, define
\[
\mc{D}_K=\<g_P+g_Q:P,Q\in\mc{P}\>_{K}.
\]

\begin{lemma}\label{lem:odd}
For every $P\in\mc{P}$ and every extension field $K$ of $\F_2$, we have
\begin{equation}\label{eq:odd}
Ng_P={\bf 1}_{\mc{G}}\quad\text{in }K^{\mc{G}}.
\end{equation}
Consequently, $\mc{D}_K\subseteq\mc{C}_K^\perp$.
\end{lemma}

\begin{proof}
Let $L$ be a generator. If $P\in L$, then $L\subseteq P^\perp$
and $L\cap T_P=\{P\}$. If $P\notin L$, then $L=L^\perp$
implies that $P^\perp$ meets $L$ in a hyperplane of $L$. Hence
\[
|L\cap T_P|=\theta_{r-1}-\theta_{r-2}=q^{r-1}.
\]
Both intersection sizes are odd, proving \eqref{eq:odd}.
It follows that $N(g_P+g_Q)=0$ for all $P,Q\in\mc{P}$, so
$\mc{D}_K\subseteq\ker_K(N)=\mc{C}_K^\perp$.
\end{proof}

Write $\mc{D}:=\mc{D}_{\F_2}$. Next, we show that $\mc{D}=\mc{C}^\perp$. To do that, let $k$ be an algebraic closure of $\F_2$ and let $G=\Sp(2r,q)$ act on $k^{\mc{P}}$ by permuting coordinates. We use the following consequence of the submodule lattice determined by Lataille, Sin and Tiep. Their symbol $m$ denotes our rank $r$, and their code $C=\mathrm{im}(\eta_{m,1})$ is $\mc{C}_k$. The statements below follow from the submodules lying below $C^\perp$ in the two lattices of their theorem.

\begin{lemma}[{Lataille-Sin-Tiep\cite[Theorem 2.13]{LST2003}}]
\label{lem:lattice}
If $r$ is odd, then $\mc{C}_k^\perp$ is a simple $kG$-module.
If $r$ is even, the only nonzero proper $kG$-submodule of
$\mc{C}_k^\perp$ is $k{\bf 1}_{\mc{P}}$.
\end{lemma}

\begin{proposition}\label{prop:cperpd}
The dual code $\mc{C}^\perp$ satisfies $\mc{C}^\perp=\mc{D}$. 
\end{proposition}

\begin{proof}
For each $\sigma\in G$, we have $\sigma(g_P)=g_{\sigma(P)}$.
Thus $\mc{D}_k$ is a $kG$-submodule of $\mc{C}_k^\perp$ by
Lemma \ref{lem:odd}. Choose three distinct points $P,Q,R$ on a
totally isotropic line. The vector $g_P+g_Q$ has coordinate $1$
at $P$ and coordinate $0$ at $R$. In particular, $\mc{D}_k$
contains a nonzero vector that is not a multiple of ${\bf 1}$. For odd $r$, simplicity of $\mc{C}_k^\perp$ in Lemma \ref{lem:lattice} implies that 
$\mc{D}_k=\mc{C}_k^\perp$. For even $r$, the same equality
follows also from Lemma \ref{lem:lattice}, since every proper
submodule is contained in $k{\bf 1}_{\mc{P}}$.

Extending the scalar field from $\F_2$ to $k$ preserves the rank
of $N$, so
\[
\dim_k(\mc{C}_k^\perp)
=|\mc{P}|-\rank_k(N)
=|\mc{P}|-\rank_{\F_2}(N)
=\dim_{\F_2}(\mc{C}^\perp).
\]
The same argument, applied to the matrix with columns
$g_P+g_Q$, implies that $\dim_k(\mc{D}_k)=\dim_{\F_2}(\mc{D})$. Since $\mc{D}_k=\mc{C}_k^\perp$, we obtain
$\dim_{\F_2}(\mc{D})=\dim_{\F_2}(\mc{C}^\perp)$. Then Lemma \ref{lem:odd} implies that $\mc{C}^\perp=\mc{D}$. 
\end{proof}

\subsection{A weight congruence and consequences for $m$-ovoids}\label{subsec:weights}

The weights of the generating vectors $g_P+g_Q$ of $\mc{C}^\perp=\mc{D}$ and their pairwise orthogonality can be read from the collinearity graph $\Gamma$. Recall from \cite{BKLP2007}
that $\Gamma$ is strongly regular with parameters
\begin{equation}\label{eq:srg}
(v,\kappa,\lambda,\mu)
=\bigl(\theta_{2r-1},\ q\theta_{2r-3},\
       \theta_{2r-3}-2,\ \theta_{2r-3}\bigr).
\end{equation}
Here $\kappa$ is the valency, and $\lambda$ and $\mu$ count the
common neighbors of two adjacent and two nonadjacent vertices,
respectively. For binary vectors $u,v$, we have the identity
\begin{equation}\label{eq:wtsupp}
\wt(u+v)=\wt(u)+\wt(v)-2|\supp(u)\cap\supp(v)|.
\end{equation}
A binary code is called {\it doubly even} if every codeword
has weight divisible by $4$.

\begin{lemma}\label{lem:double}
The code $\mc{C}^\perp$ is doubly even. Moreover,
$g_P\cdot z=0$ for every $P\in\mc{P}$ and $z\in\mc{C}^\perp$.
\end{lemma}

\begin{proof}
Since $T_P=\mc{P}\setminus N_\Gamma(P)$, we have
\begin{equation}\label{eq:weight-g}
\wt(g_P)=v-\kappa=1+q^{2r-1}\equiv 0\pmod{2}.
\end{equation}
For distinct points $P$ and $Q$, we deduce that
\begin{equation}\label{eq:TPTQ}
|T_P\cap T_Q|=
\begin{cases}
v-2\kappa+\lambda,&\text{if $P$ and $Q$ are adjacent},\\
v-2\kappa+\mu,&\text{otherwise}.
\end{cases}
\end{equation}
All four parameters in \eqref{eq:srg} are even. Thus \eqref{eq:weight-g} and \eqref{eq:TPTQ} imply that
\begin{equation}\label{eq:orth}
g_P\cdot g_Q=0,
\end{equation}
for any $P,Q\in\mc{P}$.
The span of the vectors $g_P$ is therefore self-orthogonal, so \eqref{eq:wtsupp} implies that
\begin{equation}\label{eq:wtmod}
\wt(u+v)\equiv \wt(u)+\wt(v)\pmod{4},
\end{equation}
for all $u,v\in\<g_P: P\in\mc{P}\>_{\F_2}$.

Now take $z\in\mc{C}^\perp$. By Proposition \ref{prop:cperpd}, we may assume that $z=\sum_{i=1}^t(g_{P_i}+g_{Q_i})$ where $P_i,Q_i\in\mc{P}$. 
Then \eqref{eq:weight-g} and \eqref{eq:wtmod} imply that
\[\wt(z)\equiv 2t(v-\kappa)\equiv 0\pmod{4}.\]
Therefore $\mc{C}^\perp$ is doubly even. 
Finally, take $P\in\mc{P}$, then \eqref{eq:orth} implies that $g_P\cdot z=\sum_{i=1}^t(g_P\cdot g_{P_i}+g_P\cdot g_{Q_i})=0$. This completes the proof.
\end{proof}

We now apply the weight congruence to a point set whose
intersection sizes with the generators have constant parity.

\begin{theorem}\label{thm:parity}
Let $q$ be an odd prime power, let $r\geq 2$, and let $S$ be a
set of points of $W(2r-1,q)$. If there is an
$\varepsilon\in\{0,1\}$ such that
$|S\cap L|\equiv\varepsilon\pmod{2}$ for every generator $L$, then
\begin{equation}\label{eq:parity}
|S|\equiv\varepsilon(q+1)\pmod{4}.
\end{equation}
\end{theorem}

\begin{proof}
The hypothesis is equivalent to
\begin{equation}\label{eq:NS}
N\chi_S=\varepsilon{\bf 1}_{\mc{G}}
\quad\text{over }\F_2.
\end{equation}
If $\varepsilon=0$, then $\chi_S\in\mc{C}^\perp$, and
Lemma \ref{lem:double} implies that $|S|=\wt(\chi_S)\equiv0\pmod4$.
If $\varepsilon=1$, fix a point $P$. We deduce from Lemma \ref{lem:odd} and \eqref{eq:NS} that $N(\chi_S+g_P)=0$, which implies that $z:=\chi_S+g_P$ belongs to $\mc{C}^\perp$. Lemma \ref{lem:double} then implies that
$\wt(z)\equiv0\pmod{4}$ and $g_P\cdot z=0$. Consequently, we see that
$|T_P\cap\supp(z)|$ is even. Applying
\eqref{eq:wtsupp} to $\chi_S=g_P+z$, we obtain
\[
|S|=\wt(\chi_S)\equiv\wt(g_P)=1+q^{2r-1}\equiv q+1\pmod4.
\]
The last congruence holds because $q^2\equiv1\pmod4$. This completes the proof.
\end{proof}

\begin{remark}
The modulus $4$ in \eqref{eq:parity} is best possible for every odd $q$ and every $r\geq 2$. Indeed, let $P$, $Q$ and $R$ be distinct points such that $Q\in P^\perp$ and $R\notin P^\perp$. Define
\[S_1=T_P\,\triangle\,T_Q, \quad S_2=T_P\,\triangle\, T_R.\]
By \eqref{eq:wtsupp}, \eqref{eq:weight-g} and \eqref{eq:TPTQ},
we have
\[
|S_1|=2(\kappa-\lambda)=2(q^{2r-2}+1),\qquad
|S_2|=2(\kappa-\mu)=2(q^{2r-2}-1).
\]
Since $\chi_{S_1}=g_P+g_Q$ and $\chi_{S_2}=g_P+g_R$ belong to $\mc{C}^\perp$, both $S_1$ and $S_2$ satisfy the hypothesis of Theorem \ref{thm:parity} with $\varepsilon=0$. Any modulus $d$ for which an analogue of \eqref{eq:parity} holds must divide $|S_1|-|S_2|=4$. So the largest possible modulus is $4$. 
\end{remark}

We apply Theorem \ref{thm:parity} to an $m$-ovoid of $W(2r-1,q)$ to obtain a necessary condition for the parameter $m$. 

\begin{corollary}\label{cor:divisibility}
Every $m$-ovoid of $W(2r-1,q)$, where $q$ is odd and $r\geq 2$,
satisfies
\begin{equation}\label{eq:divisibility}
4\mid m(q^{r-1}-1).
\end{equation}
\end{corollary}

\begin{proof}
Let $\varepsilon\in\{0,1\}$ be congruent to $m$ modulo $2$. Note that an $m$-ovoid of $W(2r-1,q)$ has size $m(q^r+1)$. Applying Theorem \ref{thm:parity}, we obtain
\[
m(q^r+1)\equiv\varepsilon(q+1)\equiv m(q+1)\pmod{4}.
\]
The second congruence holds because both $m-\varepsilon$ and
$q+1$ are even. Therefore
\[
4\mid m(q^r-q)=mq(q^{r-1}-1).
\]
Since $q$ is odd, this implies that $4\mid m(q^{r-1}-1)$.
\end{proof}

With this necessary condition, we can now show the complete parameter spectrum of $m$-ovoids of $W(3,q)$ for $q\equiv 3\pmod{4}$.

\begin{proof}[Proof of Theorem \ref{thm:main}(i)]
Taking $r=2$ in Corollary \ref{cor:divisibility} shows that
$4\mid m(q-1)$. When $q\equiv3\pmod{4}$, this forces $m$ to be
even. The constructions of Bamberg, Law and
Penttila \cite[Corollary 5.2]{BLP2009} show that $m$-ovoids exist for every even parameter $2\leq m\leq q-1$.
\end{proof}

When $q\equiv1\pmod{4}$, hemisystems of $W(3,q)$ have odd
parameter $\frac{q+1}{2}$ and are known to exist; see 
\cite[Section 6]{BLP2009} and \cite{CCEM2008}.
In the next section we construct examples with the smaller odd
parameter $\frac{q-3}{2}$ for $q=9,13,17$.

\section{Examples of $\frac{q-3}{2}$-ovoids of $W(3,q)$}
\label{sec:examples}

We give one example of $\frac{q-3}{2}$-ovoid of $W(3,q)$ for each $q\in\{9,13,17\}$. All three are unions of point orbits of cyclic automorphism groups and were
found using Gurobi \cite{Gurobi}. 

\subsection{An example at $q=9$}

The model that we use for $W(3,9)$ is $V=\F_9^4$ equipped with the alternating form
\[
B(x,y)=x_0y_1-x_1y_0+x_2y_3-x_3y_2.
\]
The points of $W(3,9)$ are all points of $\PG(3,9)$.
A projective line $\<u,v\>$ is totally isotropic
if and only if $B(u,v)=0$.
Let $\F_9=\F_3(\alpha)$ with $\alpha^2=2$. Consider the following map
\[\sigma: \<(x_0,x_1,x_2,x_3)\>\mapsto \<(x_0^3,x_1^3,x_2^3,x_3^3)\>.\]
Then $G:=\<\sigma\>$ is a cyclic automorphism group of $W(3,9)$ of order $2$. It has $40$ singleton orbits and $390$ orbits of length $2$ on the point set of $W(3,9)$. 
For a point $P$, write $\mc O_P$
for its $G$-orbit.

\begin{example}\label{eg:q9}
The point set $\mc{M}_9=\bigcup_{P\in S_9\cup R_9}\mc O_P$ is a $3$-ovoid of $W(3,9)$, where
{\small
\[
S_9=\left\{\begin{aligned}
&\langle(1,0,0,0)\rangle,\quad \langle(1,0,2,2)\rangle,\quad \langle(1,1,0,1)\rangle,\quad \langle(1,1,1,0)\rangle,\\
&\langle(1,1,1,2)\rangle,\quad \langle(1,2,0,1)\rangle,\quad \langle(1,2,1,0)\rangle,\quad \langle(1,2,2,1)\rangle,\\
&\langle(0,1,0,1)\rangle,\quad \langle(0,1,2,0)\rangle,\quad \langle(0,1,2,1)\rangle,\quad \langle(0,0,1,1)\rangle
\end{aligned}\right\},
\]
}
and
\[
 R_9=\{\langle(a,b,c,d)\rangle:(c,d)\in T_{a,b},\ a,b\in\F_9\},
\]
where the nonempty sets $T_{a,b}$ are listed in Table \ref{tab:q9-representatives}, and all unlisted sets are empty.

\begin{table}[htbp]
\centering
\caption{\small The nonempty sets $T_{a,b}$ defining $R_9$}\vspace{-0.5em}
\label{tab:q9-representatives}
\scriptsize
\setlength{\tabcolsep}{4pt}
\renewcommand{\arraystretch}{1.05}
\begin{tabular}{@{}cc lllll@{}}
\toprule
$a$ & $b$ & \multicolumn{5}{l}{Elements of $T_{a,b}$} \\
\midrule
$1$ & $0$ & $(0,\alpha+1),$ & $(1,\alpha+1),$ & $(2,\alpha),$ & $(\alpha,2\alpha),$ &\\
 &  & $(\alpha+1,\alpha),$ & $(\alpha+2,0),$ & $(\alpha+2,2)$ &  \\
\addlinespace[3pt]
$1$ & $1$ & $(0,\alpha),$ & $(1,\alpha),$ & $(2,\alpha+2),$ & $(\alpha,0),$ \\
 &  & $(\alpha,\alpha+2),$ & $(\alpha,2\alpha),$ & $(\alpha,2\alpha+2),$ & $(\alpha+1,\alpha),$ \\
 &  & $(\alpha+1,\alpha+1),$ & $(\alpha+1,2\alpha+1),$ & $(\alpha+2,\alpha)$ &  \\
\addlinespace[3pt]
$1$ & $2$ & $(0,\alpha+2),$ & $(2,\alpha+1),$ & $(\alpha,1),$ & $(\alpha,\alpha+2),$ \\
 &  & $(\alpha,2\alpha),$ & $(\alpha,2\alpha+2),$ & $(\alpha+2,0),$ & $(\alpha+2,1),$ \\
 &  & $(\alpha+2,\alpha),$ & $(\alpha+2,\alpha+2),$ & $(\alpha+2,2\alpha+2)$ &  \\
\addlinespace[3pt]
$1$ & $\alpha$ & $(0,1),$ & $(0,2),$ & $(0,2\alpha+2),$ & $(1,1),$ &$(1,2),$  \\
 &  & $(1,\alpha+2),$ & $(1,2\alpha+1),$ & $(1,2\alpha+2),$ &$(2,1),$ & $(2,\alpha)$,\\
 &  & $(2,2\alpha),$ & $(\alpha,0),$&$(\alpha,\alpha),$ & $(\alpha,2\alpha+1),$ & $(\alpha+1,2\alpha),$ \\
 &  & $(\alpha+1,2\alpha+2),$&$(\alpha+2,0),$ & $(\alpha+2,1),$ & $(2\alpha,2),$ & $(2\alpha,\alpha+1),$ \\
 &  & $(2\alpha+1,\alpha),$ & $(2\alpha+1,\alpha+1),$ & $(2\alpha+1,2\alpha),$ & $(2\alpha+2,0),$ &$(2\alpha+2,2\alpha)$  \\
\addlinespace[3pt]
$1$ & $\alpha+1$ & $(0,1),$ & $(0,2\alpha),$ & $(0,2\alpha+2),$ & $(1,\alpha+2),$ & $(1,2\alpha+2),$ \\
 &  & $(2,\alpha+2),$ & $(\alpha,0),$ & $(\alpha,\alpha+2),$& $(\alpha,2\alpha),$ & $(\alpha+1,0),$ \\
 &   & $(\alpha+1,2),$ & $(\alpha+1,\alpha+1),$& $(\alpha+1,\alpha+2),$ & $(\alpha+1,2\alpha+2),$ & $(\alpha+2,2),$ \\
 &   & $(\alpha+2,\alpha),$ & $(\alpha+2,\alpha+1),$ & $(2\alpha,0),$ & $(2\alpha,\alpha+1),$ & $(2\alpha+2,\alpha),$ \\
 &  & $(2\alpha+2,\alpha+1),$ & $(2\alpha+2,\alpha+2),$ & $(2\alpha+2,2\alpha),$ & $(2\alpha+2,2\alpha+1),$ &$(2\alpha+2,2\alpha+2)$  \\
\addlinespace[3pt]
$1$ & $\alpha+2$ & $(0,\alpha),$ & $(0,\alpha+1),$ & $(0,2\alpha),$ & $(1,0),$& $(1,1),$ \\
 &   & $(1,\alpha+1),$ & $(2,2\alpha+1),$ & $(\alpha,1),$& $(\alpha,\alpha),$ & $(\alpha+1,\alpha+2),$ \\
 &   & $(\alpha+1,2\alpha+2),$ & $(\alpha+2,1),$& $(\alpha+2,2),$ & $(2\alpha,0),$ & $(2\alpha,1),$  \\
 &  & $(2\alpha,\alpha),$ & $(2\alpha,\alpha+1),$ & $(2\alpha,\alpha+2),$ & $(2\alpha,2\alpha+2),$ & $(2\alpha+1,\alpha+2),$ \\
 &  & $(2\alpha+1,2\alpha+2),$ & $(2\alpha+2,0),$ & $(2\alpha+2,1),$ & $(2\alpha+2,2),$ & $(2\alpha+2,2\alpha)$ \\
\addlinespace[3pt]
$0$ & $1$ & $(0,\alpha+1),$ & $(2,\alpha+2),$ & $(\alpha,2),$ & $(\alpha,2\alpha+1),$ \\
 &  & $(\alpha+1,1),$ & $(\alpha+1,\alpha+1),$ & $(\alpha+1,2\alpha+1),$ & $(\alpha+2,0),$ \\
 &  & $(\alpha+2,1),$ & $(\alpha+2,\alpha),$ & $(\alpha+2,2\alpha+1)$ &  \\
\addlinespace[3pt]
$0$ & $0$ & $(1,\alpha),$ & $(1,\alpha+1)$ &  &  \\
\bottomrule
\end{tabular}
\end{table}

The $12$ points in $S_9$ have singleton $G$-orbits. The $117$
points in $R_9$ represent distinct orbits of length $2$, so
$|\mc M_9|=12+2\cdot117=246=3(9^2+1)$. The full automorphism group of $\mc{M}_9$ in $\PGammaSp(4,9)$ is $\<\sigma\>\cong C_2$.
\end{example}

This example together with the known results determines the complete parameter spectrum of $W(3,9)$.

\begin{proof}[Proof of Theorem \ref{thm:main}(ii)]
The constructions in \cite[Corollary 5.2]{BLP2009} yield $m$-ovoids of $W(3,9)$ for all even $m$, and a hemisystem yields $m=5$ \cite[Section 6]{BLP2009}. Our Example \ref{eg:q9} and its complement provides $m=3$ and $m=7$, respectively. The nonexistence of ovoids rules out $m=1$ and $m=9$. This completes the proof.
\end{proof}

\subsection{Examples with $q\in \{13,17\}$}

Suppose that $q\equiv 13,17\pmod{20}$. In this case, we use a field model for $W(3,q)$. Let $V=\F_{q^4}$ and view it as a 4-dimensional vector space over $\F_q$. 
Choose $\delta\in \F_{q^4}^*$ with $\delta^{q^2}=-\delta$, and define
\[
 B_\delta(x,y)=\Tr_{q^4/q}(\delta x y^{q^2}).
\]
The form $B_\delta$ is a nondegenerate alternating $\F_q$-bilinear
form on $V$. We use $(V,B_\delta)$ as our model for $W(3,q)$. The point set of $W(3,q)$ is $\{\<x\>_{\F_q}: x\in \F_{q^4}^*\}$, and two points $\<x\>_{\F_q}$ and $\<y\>_{\F_q}$ are collinear if and only if $B_\delta(x,y)=0$.

Let $\omega$ be a primitive element of $\F_{q^4}$ and let $g=\omega^{10(q^2-1)}$. Define 
\[\tau: \<x\>_{\F_q}\mapsto \<gx\>_{\F_q}.\] 
Then $G:=\<\tau\>$ is an automorphism group of $W(3,q)$ of order $d:=\frac{q^2+1}{10}$. It acts semiregularly on the point set of $W(3,q)$. The orbits are
\[
\Omega_j=\{\< \omega^{j+ks}\>_{\F_q}:0\leq k<d\},\qquad 0\leq j<s,
\]
where $s=10(q+1)$, and each orbit has length $d$.

For the two examples below, choose $\omega$ to have minimal polynomial
$f_q(X)$ over $\F_q$, where
\[
f_{13}(X)=X^4+X^2+X+2,\qquad f_{17}(X)=X^4+X+11,
\]
and take $\delta=\omega-\omega^{q^2}$.

\begin{example}\label{eg:q13}
The point set $\mc M_{13}=\bigcup_{j\in I_{13}}\Omega_j$ is a
$5$-ovoid of $W(3,13)$, where
\[
I_{13}=\left\{\small
\begin{aligned}
&0,1,2,8,9,13,15,16,17,19,20,30,42,44,45,46,54,61,63,64,\\
&67,68,69,71,75,78,82,85,86,90,92,93,94,103,104,107,110,\\
&111,116,117,118,119,123,127,128,131,132,135,136,139
\end{aligned}
\right\}.
\]
Here $|I_{13}|=50$ and each orbit has length $17$, giving
$|\mc M_{13}|=850=5(13^2+1)$. The full automorphism group of $\mc{M}_{13}$ in $\PGammaSp(4,13)$  is $G=\<\tau\>\cong C_{17}$.
\end{example}

\begin{example}\label{eg:q17}
The point set $\mc M_{17}=\bigcup_{j\in I_{17}}\Omega_j$ is a
$7$-ovoid of $W(3,17)$, where
\[
I_{17}=\left\{\small
\begin{aligned}
&0, 2, 5, 6, 7, 10, 11, 12, 13, 14, 18, 19, 23, 24, 28, 29, 32, 37, 42, 45, 46, \\
&47, 48, 51, 63, 64, 67, 68, 69, 70, 72, 73, 74, 81, 84, 86, 89, 95, 97, 98, \\
&100, 101, 102, 104, 105, 106, 111, 113, 118, 119, 121, 123, 126, 132, 133,\\ 
&135, 137, 140, 141, 145, 146, 160, 164, 166, 169, 170, 175, 177, 178, 179
\end{aligned}
\right\}.
\]
Here $|I_{17}|=70$ and each orbit has length $29$, giving
$|\mc M_{17}|=2030=7(17^2+1)$. The full automorphism group of $\mc{M}_{17}$ in $\PGammaSp(4,17)$ is $G=\<\tau\>\cong C_{29}$.
\end{example}

These examples share the following property, which has some interesting consequences. 

\begin{proposition}
Let $q\in\{9,13,17\}$, and let $\mc{M}_q$ be the $\frac{q-3}{2}$-ovoid
of $W(3,q)$ constructed above. Let $A\subseteq\mc{M}_q$. If there exists $\varepsilon \in \{0,1\}$ such that $|A\cap L|\equiv \varepsilon\pmod{2}$ for every line $L$, then $A=\varnothing$ or $A=\mc{M}_q$. 
\end{proposition}

\begin{proof}
Let $N_{q}$ be the binary incidence matrix whose rows are indexed by all lines of $W(3,q)$ and whose columns are indexed by the points of $\mc{M}_q$. We verified by computer that $N_q$ has full column rank over $\F_2$, so its kernel is trivial.  

Write $\chi'_A=\chi_A|_{\mc{M}_q}$. Since every row of $N_q$ has odd weight, we have $N_q{\bf 1}={\bf 1}$. Thus
\[
N_q(\chi'_A+\varepsilon{\bf 1})={\bf 0}.
\]
Since the kernel of $N_q$ is trivial, we obtain $\chi'_A=\varepsilon{\bf 1}$. Hence $A=\varnothing$ or $A=\mc{M}_q$.
\end{proof}

In the sense of \cite{BKLP2007}, an $m$-ovoid is called {\it irreducible} if it does not contain any $m'$-ovoids with $0<m'<m$. The above proposition shows that $\mc{M}_q$ contains no $m'$-ovoid with $0<m'<\frac{q-3}{2}$. Thus $\mc{M}_q$ is irreducible. 

A {\it hyperoval} of a generalized quadrangle is a nonempty point
set meeting every line in $0$ or $2$ points. The case
$\varepsilon=0$ in the proposition therefore shows that none of the three examples
contains a hyperoval.

\section{Final remarks}\label{sec:final}

Theorem \ref{thm:main} determines the complete parameter spectrum of $m$-ovoids of $W(3,q)$ for $q\equiv3\pmod{4}$ and for $q=9$.
For $q=5$, the known results give the spectrum $\{0,2,3,4,6\}$.
For $q>9$ with $q\equiv1\pmod{4}$, every even parameter and the hemisystem parameter are known to occur. It remains to determine which other odd parameters occur. The following proposition provides a restriction on the orders of the linear stabilizers of such $m$-ovoids.

\begin{proposition}
Let $q$ be an odd prime power, and let $\mc{M}$ be an $m$-ovoid of $W(3,q)$. If $m$ is odd and $m\neq \frac{q+1}{2}$, then the stabilizer of $\mc{M}$ in $\PGSp(4,q)$ has odd order.
\end{proposition}
\begin{proof}
Let $G$ be the stabilizer of $\mc{M}$ in $\PGSp(4,q)$. It suffices to show that $G$ has no involution. Suppose to the contrary that $g=\overline{A}\in G$ is an involution, where $A\in \GSp(4,q)$. Thus $A^2=cI$ for some $c\in \F_q^*$.

We first show that we may assume that $A^2=I$. Let $B$ be the defining alternating form on $V=\F_q^4$. By the Chevalley--Warning theorem, there exists a nonzero vector $x\in V$ such that $B(x,Ax)=0$. If $x$ is an eigenvector of $A$, then $\<x\>_{\F_q}$ is a fixed point of $g$.
Otherwise $L=\<x,Ax\>_{\F_q}$ is a line of $W(3,q)$, which is invariant under $g$ since $A^2=cI$. As $L\cap\mc{M}$ is $g$-invariant and has odd size $m$, it contains a fixed point of $g$. In either case, $g$ has a fixed point, say $\<v\>_{\F_q}$. Then $Av=\lambda v$ for some $\lambda\in\F_q^*$. It follows that $\lambda^2v=A^2v=cv$, so $c=\lambda^2$. Replacing $A$ by $\lambda^{-1}A$, we may assume that $A^2=I$.

Since $q$ is odd, we have $V=U\oplus W$, where $U=\ker(A-I)$ and $W=\ker(A+I)$. Both $U$ and $W$ are nonzero since $g$ is an involution.
Let $\mu\in\F_q^*$ be the multiplier of $A$, that is,
$B(Ax,Ay)=\mu B(x,y)$ for all $x,y\in V$.
Since
\[
B(x,y)=B(A^2x,A^2y)=\mu^2 B(x,y),
\]
we have $\mu=\pm1$.

For any nonzero vectors $u\in U$ and $w\in W$ with $B(u,w)=0$, the line
\[
L_{u,w}=\{\<w\>_{\F_q}\}\cup
\{\<u+tw\>_{\F_q}:t\in\F_q\}
\]
of $W(3,q)$ is invariant under $g$. The only fixed points of $g$ on this line are $\<u\>_{\F_q}$ and $\<w\>_{\F_q}$. Since $m$ is odd, exactly one of these two points belongs to $\mc{M}$.

If $\mu=1$, then for any $u\in U$ and $w\in W$, we have $B(u,w)=B(Au,Aw)=-B(u,w)$. Thus $U\perp W$, and the restrictions of $B$ to $U$ and $W$ are both nondegenerate.
Consequently, $\dim(U)=\dim(W)=2$.
Since every point of $\PG(U)$ is collinear with every point of $\PG(W)$, one of the lines $\PG(U)$ and $\PG(W)$ is contained in $\mc{M}$ and the other is disjoint from $\mc{M}$.
There are $(q+1)^2$ distinct lines $L_{u,w}$, each containing
exactly $m-1$ points of $\mc{M}$ outside $\PG(U)\cup\PG(W)$.
Since $V=U\oplus W$, every point outside $\PG(U)\cup\PG(W)$
lies on exactly one such line. Thus
\[
m(q^2+1)=|\mc{M}|=(q+1)+(q+1)^2(m-1),
\]
which implies that $m=\frac{q+1}{2}$, a contradiction.

If $\mu=-1$, then for any $u_1,u_2\in U$, we have $B(u_1,u_2)=-B(Au_1,Au_2)=-B(u_1,u_2)$. Thus $U$ is totally isotropic. Similarly, $W$ is totally isotropic. Hence both $U$ and $W$ have dimension at most two. Together with $V=U\oplus W$, this implies that $\dim(U)=\dim(W)=2$.
Hence $\PG(U)$ and $\PG(W)$ are disjoint lines of $W(3,q)$. By the generalized quadrangle axiom, each point of $\PG(U)$ is collinear with a unique point of $\PG(W)$, and vice versa.
This gives $q+1$ pairs of collinear points, and exactly one point of each pair belongs to $\mc{M}$. Therefore
\[
2m=|\mc{M}\cap(\PG(U)\cup\PG(W))|=q+1,
\]
again a contradiction. This completes the proof.
\end{proof}

Our examples for $q=9,13,17$ all have parameter $\frac{q-3}{2}$,
the largest odd integer below the hemisystem parameter $\frac{q+1}{2}$.
This suggests the following question.

\begin{problem}
Are there infinitely many prime powers $q\equiv1\pmod{4}$ for
which $W(3,q)$ admits a $\frac{q-3}{2}$-ovoid?
\end{problem}

\section*{Declaration on the use of generative AI}
During the preparation of this work, the author used GPT-6 Astra (OpenAI) to explore proof strategies and to identify the relevant literature. The author verified all mathematical content and takes full responsibility for the content of the paper.

\section*{Acknowledgement} 
The author acknowledges the support of the National Natural Science Foundation of China (grant No. 12461061), and the support of the Yunnan Fundamental Research Projects (grant No. 202601AT070176).

\end{document}